\documentclass[11pt]{amsart}
\usepackage[utf8]{inputenc}
\usepackage{amsmath,amssymb,amsthm}
\usepackage[margin=1.15in]{geometry}
\usepackage{tikz}
\usetikzlibrary{arrows.meta}
\usepackage[colorlinks=true,linkcolor=blue,citecolor=blue,urlcolor=blue]{hyperref}

\newtheorem{theorem}{Theorem}[section]
\newtheorem{lemma}[theorem]{Lemma}
\newtheorem{proposition}[theorem]{Proposition}
\newtheorem{corollary}[theorem]{Corollary}
\newtheorem{question}[theorem]{Question}
\newtheorem*{thmA}{Theorem A}
\newtheorem*{thmB}{Theorem B}
\newtheorem*{thmC}{Theorem C}
\theoremstyle{definition}
\newtheorem{definition}[theorem]{Definition}
\theoremstyle{remark}
\newtheorem{remark}[theorem]{Remark}

\newcommand{\Si}{S^1}
\newcommand{\R}{\mathbb{R}}
\newcommand{\Z}{\mathbb{Z}}
\newcommand{\tA}{\tilde A}
\newcommand{\Cpm}{C_{\pm}}
\newcommand{\dH}{d_{\mathrm{H}}}
\newcommand{\cO}{\mathcal{O}}
\DeclareMathOperator{\osc}{osc}
\DeclareMathOperator{\diam}{diam}

\DeclareMathOperator{\dist}{dist}

\begin{document}

\title{Orbits of the pseudo-circle revisited}

\author{Jan P. Boro\'nski}
\address{National Supercomputing Centre IT4Innovations, University of Ostrava, 30.~dubna~22,
70103 Ostrava, Czech Republic}
\email{jan.boronski@osu.cz}
\address{Faculty of Mathematics and Computer Science, Jagiellonian University in Krak\'ow,
ul. Łojasiewicza 6, 30-348 Kraków, Poland}
\email{jan.boronski@uj.edu.pl}
\date{\today}

\begin{abstract}
Let $P$ be the pseudo-circle. We show that for every $x\in P$ the set
$\{f(x): f\colon P\to P \text{ a continuous surjection}\}$ is of the first category in $P$. As a
consequence, $P$ contains a Cantor set of points, neither of which can be mapped to each other by a
continuous surjection of $P$; in particular, the homeomorphism group of $P$ has $2^{\aleph_0}$
orbits, each of the first category. This strengthens results of Kennedy and Rogers and of Sturm, and
addresses a question of Kuperberg and Gammon.
\end{abstract}


\maketitle

\section{Introduction}

A \emph{continuum} is a compact connected metric space. A continuum $X$ is \emph{homogeneous} if for
any $x,y\in X$ there is a homeomorphism $h$ of $X$ with $h(x)=y$, and \emph{continuously
homogeneous} if for any $x,y\in X$ there is a continuous surjection $f\colon X\to X$ with $f(x)=y$.
The pseudo-circle $P$, constructed by Bing \cite{bing51}, is the hereditarily indecomposable circle-like continuum that separates
the plane. Besides continuum theory, the pseudo-circle and its relatives, the pseudo-solenoids, appear in smooth dynamics,
\cite{kennedy-yorke94}, \cite{kennedy-yorke95}, \cite{kennedy-yorke96}, complex dynamics
\cite{cheritat}, \cite{herman}, and rotation theory and topological dynamics on surfaces
\cite{beguin}, \cite{boronski-oprocha15}, \cite{cinc-oprocha24}. Its nonhomogeneity was proved independently by
Fearnley \cite{fearnley} and by Rogers \cite{rogers70}. On the other hand, Handel \cite{handel} showed that $P$ admits a minimal
homeomorphism, so every orbit of the homeomorphism group of $P$ is dense; that is, $P$ is nearly
homogeneous. Kennedy and Rogers \cite{kennedy-rogers}
showed that the homeomorphism group of $P$ has uncountably many orbits, each of which is a union of
uncountably many composants. Sturm \cite{sturm} showed that the pseudo-circle and the
pseudo-solenoids are not even continuously homogeneous, by exhibiting two points $z$ and $z'$ such that $f(z')\neq z$ for any self-surjection $f$.

Kuperberg and Gammon \cite{kuperberg-gammon} gave a short proof of the nonhomogeneity of $P$. Embedding $P$ in an annulus $A$, they considered the preimage $C=\tau^{-1}(P)$ in the universal cover $\tA$, and
compactified $\tA$ by two points $a$ and $b$, one at each end. By a theorem of Bellamy and Lewis
\cite{bellamy-lewis} the continuum $C\cup\{a,b\}$ is a pseudo-arc, and the composants $K(a)$ and $K(b)$ of $a$ and $b$ in it are different
\cite[Remark]{kuperberg-gammon}. A homeomorphism of $P$ lifts to a homeomorphism of this pseudo-arc
that fixes or interchanges $a$ and $b$, hence preserves $K(a)\cup K(b)$. They asked:

\begin{question}[{Kuperberg--Gammon \cite{kuperberg-gammon}}]\label{q:kg}
Can the sets $\tau(K(a)-\{a\})$ and $\tau(K(b)-\{b\})$ be used to classify the composants of the
pseudo-circle?
\end{question}

In the present paper, we take a fresh look at their proof, which leads to a considerable strengthening of their and other aforementioned results. For a point $w$ of
$C$ let $\Gamma(w)$ be the union of all subcontinua of $C$ that contain $w$; following \cite{kuperberg-gammon} we call it
the \emph{supercomposant} of $w$. Writing $t\colon\tA\to\R$ for the height (second coordinate) in the universal cover, we
show (Lemma~\ref{lem:types}) that $\Gamma(w)$ is unbounded above and bounded below if $w$ lies in
the composant of the added point at the top end; bounded above and unbounded below if $w$ lies in the
composant of the added point at the bottom end; and unbounded in both directions otherwise. Accordingly the points of $P$ fall into three classes $P^+$, $P^-$ and $P^0$,
and $P^{\pm}$ are exactly the two sets of Question~\ref{q:kg}. Positive and negative boundedness is a
property that survives continuous surjections:

\begin{thmA}
Every continuous surjection $f\colon P\to P$ has nonzero degree $d$, maps $P^0$ into $P^0$, and maps
$P^+\cup P^-$ into itself, preserving $P^+$ and $P^-$ if $d>0$ and exchanging them if $d<0$. In
particular, $P$ is not continuously homogeneous.
\end{thmA}

The classes $P^{\pm}$ are of the first category, and $P^0$ is residual (Lemma~\ref{lem:meager}). Supplementing the bounded/unbounded dichotomy by a more detailed study of how the supercomposants grow,
we show that the classes are very far from being orbits:

\begin{thmB}
For every $x\in P$, the set $\cO(x)=\{f(x): f\colon P\to P\text{ a continuous surjection}\}$ is of
the first category in $P$.
\end{thmB}

Combining Theorem B with the Kuratowski--Ulam theorem and Mycielski's theorem, we obtain:

\begin{thmC}
There is a Cantor set $K\subseteq P^0$ such that no continuous surjection $f\colon P\to P$ maps a
point of $K$ to another point of $K$. Consequently the homeomorphism group of $P$ has $2^{\aleph_0}$
orbits, each of the first category in $P$, and $P^0$ meets $2^{\aleph_0}$ of them.
\end{thmC}

By \cite{kennedy-rogers} each orbit of the homeomorphism group is a union of composants, so Theorem C
says that the composants of $P$ fall into $2^{\aleph_0}$ classes under homeomorphisms, and $2^{\aleph_0}$
of these classes lie in $P^0$. This is our answer to Question~\ref{q:kg}: the sets $P^+$ and $P^-$ are
invariants of the classification (Theorem A), but they do not classify the composants, because their
complement $P^0$ contains $2^{\aleph_0}$ pairwise inequivalent composants. The invariant that
distinguishes them is the growth pattern of the supercomposants, introduced in Section~\ref{sec:B}.
In Section~\ref{sec:sol} we note that Theorems A, B and C extend to pseudo-solenoids.

The proofs use only a few properties of the pseudo-circle: the theorem of Bellamy and Lewis together
with the fact that $a$ and $b$ lie in different composants, the fact that every proper subcontinuum
of $P$ is a pseudo-arc, Cook's theorem that every map onto a hereditarily indecomposable continuum is
confluent, and the existence of Whitney maps. In particular the proofs of Theorems A and B do not lift
continuous surjections of $P$ to the cover; such lifts do exist, and in Section~\ref{sec:A} we also
give an alternative proof of Theorem A along the lines of \cite{kuperberg-gammon} that uses them.

\section{The annulus, its universal cover and supercomposants}\label{sec:setting}

\subsection{Setting}
Let $I=[0,1]$, $A=I\times\Si$ and $\tA=I\times\R$, with the covering map
\[\tau\colon\tA\to A,\qquad \tau(y,t)=(y,e^{2\pi it}).\]
We write $t\colon\tA\to\R$ for the second coordinate (the \emph{height}) and $\sigma\colon\tA\to\tA$,
$\sigma(y,t)=(y,t+1)$, for the generator of the group of deck transformations; for $w\in\tA$ and
$n\in\Z$ we write $w+n=\sigma^n(w)$. Let $\tA_\pm=\tA\cup\{-\infty,+\infty\}$ be the two-point
compactification of $\tA$, in which the sets $I\times(n,\infty)\cup\{+\infty\}$ and
$I\times(-\infty,-n)\cup\{-\infty\}$, $n\in\mathbb{N}$, form neighbourhood bases of $+\infty$ and
$-\infty$; it is a disc, and $\sigma$ extends to a homeomorphism of $\tA_\pm$ fixing $\pm\infty$.

Let $P\subset A$ be a pseudo-circle embedded as in \cite{kuperberg-gammon}, so that
$\phi=\pi_2|P\colon P\to\Si$ is essential, where $\pi_2\colon A\to\Si$ is the projection. Since $P$
is the inverse limit of circles with bonding maps of degree one, the group $[P,\Si]$ of homotopy
classes of maps $P\to\Si$, with pointwise multiplication, is isomorphic to $\check H^1(P;\Z)\cong\Z$,
and for this embedding it is generated by the class of $\phi$. Thus every map $\psi\colon P\to\Si$ is
homotopic to $\phi^d$ for a unique $d\in\Z$, the \emph{degree} of $\psi$; here
$\phi^d(z)=\phi(z)^d$. If $\psi\simeq\phi^d$, then $\psi\phi^{-d}$ is homotopic to a constant, so
\begin{equation}\label{eq:u}
\psi=\phi^d\cdot e^{2\pi iu}\qquad\text{for a map }u\colon P\to\R .
\end{equation}
The \emph{degree} of a continuous surjection $f\colon P\to P$ is the degree of $\phi\circ f$.

A map $\alpha$ of a compact space $M$ into $\Si$ is \emph{inessential} if it is homotopic to a
constant, equivalently if $\alpha=e^{2\pi ih}$ for a map $h\colon M\to\R$, a \emph{lift} of
$\alpha$. If $M$ is connected, two lifts of $\alpha$ differ by an integer constant, so for $z\in M$
and $c\in\R$ with $e^{2\pi ic}=\alpha(z)$ there is exactly one lift with value $c$ at $z$.

Let
\[C=\tau^{-1}(P)\subset\tA\qquad\text{and}\qquad \Cpm=C\cup\{-\infty,+\infty\}\subset\tA_\pm .\]

\begin{theorem}[Bellamy--Lewis \cite{bellamy-lewis}, see \cite{kuperberg-gammon}]\label{thm:bl}
$\Cpm$ is a pseudo-arc, and the composants $K(+\infty)$ and $K(-\infty)$ of $+\infty$ and $-\infty$
in $\Cpm$ are different.
\end{theorem}

The above theorem follows from the fact that, for every $\epsilon>0$, a circular $\epsilon$-chain covering $P$, lifts to an $\epsilon$-chain from $-\infty$ to $+\infty$ covering $\Cpm$, so $-\infty$ and $+\infty$ cannot be in the same composant. We shall use the following standard facts about continua (see \cite{nadler}). A continuum is
\emph{hereditarily indecomposable} if each of its subcontinua is indecomposable, i.e.\ not the union
of two proper subcontinua. In a hereditarily indecomposable continuum, two subcontinua that meet are
nested, since their union is an indecomposable continuum; in particular the subcontinua containing a
given point form a chain. The \emph{composant} of a point $p$ of a continuum $X$ is the union of all
proper subcontinua of $X$ containing $p$. If $X$ is indecomposable and nondegenerate, then its
composants are pairwise disjoint, each of them is dense in $X$ and is the union of countably many
proper subcontinua of $X$, each proper subcontinuum of $X$ is nowhere dense in $X$, and there are
$2^{\aleph_0}$ composants. Every nondegenerate proper subcontinuum of $P$ is a pseudo-arc
\cite{bing51}, \cite{fearnley}; in particular it is arc-like, so every map from it into $\Si$ is
inessential. Finally, every map of a continuum onto a hereditarily indecomposable continuum is
confluent \cite{cook}: if $f\colon X\to Y$ is such a map, $N\subseteq Y$ is a subcontinuum and $M$
is a component of $f^{-1}(N)$, then $f(M)=N$.

\subsection{Lifting subcontinua}

\begin{lemma}\label{lem:lift}
Let $N$ be a proper subcontinuum of $P$, $z\in N$ and $w\in\tau^{-1}(z)$. Let $\tilde N_w$ be the
component of $\tau^{-1}(N)$ containing $w$. Then $\tilde N_w$ is compact, $\tau$ maps it
homeomorphically onto $N$, and
\[t\circ\bigl(\tau|\tilde N_w\bigr)^{-1}\colon N\to\R\]
is the lift of $\phi|N$ with value $t(w)$ at $z$.
\end{lemma}

\begin{proof}
Let $h$ be the lift of $\phi|N$ with $h(z)=t(w)$, and let
$N^*=\{(\pi_1(m),h(m)):m\in N\}$, where $\pi_1\colon A\to I$ is the projection. Then $N^*$ is a
continuum containing $w$, and $\tau$ maps it homeomorphically onto $N$. Every point of
$\tau^{-1}(N)$ has the form $(\pi_1(m),h(m)+n)$ with $m\in N$ and $n\in\Z$, so
$\tau^{-1}(N)=\bigcup_{n\in\Z}(N^*+n)$. The sets $N^*+n$ are pairwise disjoint, compact, and
each bounded set meets only finitely many of them; so they are open in $\tau^{-1}(N)$, and being
connected, they are its components. Hence $\tilde N_w=N^*$.
\end{proof}

\begin{lemma}\label{lem:inj}
Let $B\subseteq C$ be a continuum. Then $\tau|B$ is injective and $\tau(B)\neq P$.
\end{lemma}

\begin{proof}
By Theorem~\ref{thm:bl}, $B$ is a pseudo-arc. Suppose $x\neq y$ are points of $B$ with $\tau(x)=\tau(y)$; then $y=x+n$ for some
$n\neq0$, and $y\in B\cap(B+n)$. The continua $B$ and $B+n$ meet, so they are nested. If
$B\subseteq B+n$, then $B-kn\subseteq B$ for all $k\in\mathbb{N}$, so $B$ contains the points
$x-kn$, whose heights are unbounded; this contradicts the compactness of $B$. The case
$B+n\subseteq B$ is the same. Hence $\tau|B$ is injective. If $\tau(B)=P$, then $\tau|B$ is a
homeomorphism onto $P$; a contradiction.
\end{proof}

\subsection{Supercomposants and their heights}

\begin{definition}\label{def:Gamma}
For $w\in C$, the \emph{supercomposant} $\Gamma(w)$ of $w$ is the union of all subcontinua of $C$
that contain $w$. For $z\in P$ and a proper subcontinuum $N$ of $P$ containing $z$, let
$\phi_{N,z}\colon N\to\R$ be the lift of $\phi|N$ with $\phi_{N,z}(z)=0$, and let
\[D(z)=\bigcup\bigl\{\phi_{N,z}(N):\ N\text{ a proper subcontinuum of }P\text{ with }z\in N\bigr\}\subseteq\R .\]
\end{definition}

The sets $\phi_{N,z}(N)$ are compact intervals containing $0$, and they form a chain. So $D(z)$ is
an interval containing $0$.

\begin{lemma}\label{lem:D}
For $w\in C$ and $z=\tau(w)$ we have $\Gamma(w)=\bigcup_N\tilde N_w$, the union over all proper
subcontinua $N$ of $P$ containing $z$, and
\[t\bigl(\Gamma(w)\bigr)=t(w)+D(z).\]
Moreover $\Gamma(w+n)=\Gamma(w)+n$ for $n\in\Z$, and $\tau$ maps $\Gamma(w)$ bijectively onto the
composant of $z$ in $P$.
\end{lemma}

\begin{proof}
Each $\tilde N_w$ is a continuum in $C$ containing $w$ (Lemma~\ref{lem:lift}), so it lies in
$\Gamma(w)$. Conversely, let $B\subseteq C$ be a continuum containing $w$. By Lemma~\ref{lem:inj},
$N=\tau(B)$ is a proper subcontinuum of $P$ containing $z$, and $B$ is a connected subset of
$\tau^{-1}(N)$ containing $w$, so $B\subseteq\tilde N_w$. This proves the first assertion, and the
formula for the heights follows from Lemma~\ref{lem:lift}. The equality $\Gamma(w+n)=\Gamma(w)+n$
holds because $\sigma^n$ is a homeomorphism of $C$. The image $\tau(\Gamma(w))=\bigcup_N N$ is the
composant of $z$; and $\tau$ is injective on $\Gamma(w)$ because any two points of $\Gamma(w)$ lie in
a common $\tilde N_w$.
\end{proof}

\begin{figure}
    \centering
    \includegraphics[width=0.75\linewidth]{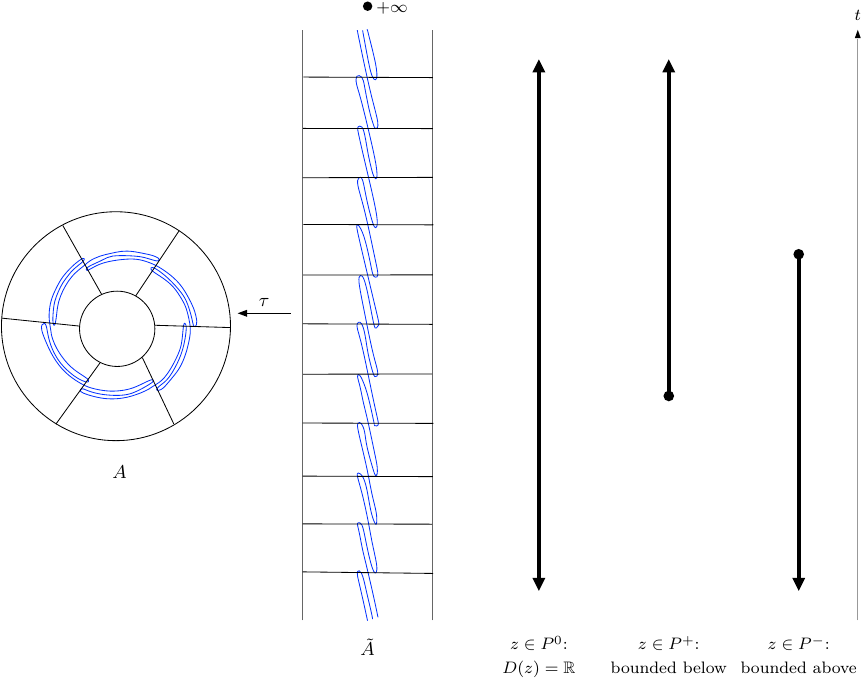}
    \caption{Left: a schematic approximation of the pseudo-circle in the annulus $A$; middle: the preimage under $\tau$ in the strip $\tA$; right: the three possible shapes of the set of
heights $t(\Gamma(w))=t(w)+D(z)$ of a supercomposant.}
\label{fig:types}
\end{figure}

The following lemma is the observation behind this paper: in the language of the cover, the fact
that $+\infty$ and $-\infty$ lie in different composants of the pseudo-arc $\Cpm$ is a statement
about positive and negative boundedness of supercomposants (see Figure~\ref{fig:types}).

\begin{lemma}\label{lem:types}
Let $w\in C$.
\begin{enumerate}
\item If $w\in K(+\infty)$, then $\Gamma(w)$ is bounded below and unbounded above.
\item If $w\in K(-\infty)$, then $\Gamma(w)$ is bounded above and unbounded below.
\item If $w\notin K(+\infty)\cup K(-\infty)$, then $\Gamma(w)$ is the composant of $w$ in $\Cpm$, and
it is unbounded above and below.
\end{enumerate}
\end{lemma}

\begin{proof}
(1) The subcontinua of $\Cpm$ containing $w$ form a chain. Let $M_0$ be the intersection of those
that also contain $+\infty$; it is a continuum containing $w$ and $+\infty$, the smallest such. Since
$w\in K(+\infty)$, some proper subcontinuum of $\Cpm$ contains $w$ and $+\infty$; it does not contain
$-\infty$, since otherwise $+\infty$ and $-\infty$ would lie in the same composant, contrary to
Theorem~\ref{thm:bl}. So $-\infty\notin M_0$, and $M_0\setminus\{+\infty\}$ is bounded below.

We claim that $\Gamma(w)$ is the composant $L$ of $w$ in $M_0$. A subcontinuum $B$ of $C$
containing $w$ is a subcontinuum of $\Cpm$ not containing $+\infty$; as $B$ and $M_0$ are nested and
$+\infty\in M_0\setminus B$, we get $B\subseteq M_0$, and $B$ is a proper subcontinuum of $M_0$; so
$B\subseteq L$. Conversely, a proper subcontinuum of $M_0$ containing $w$ contains neither $+\infty$, by the
minimality of $M_0$, nor $-\infty$, since $-\infty\notin M_0$; so it is a subcontinuum of $C$ containing $w$, and it lies
in $\Gamma(w)$. Hence $\Gamma(w)=L\subseteq M_0\setminus\{+\infty\}$ is bounded below. Since $M_0$ is
a nondegenerate indecomposable continuum, $L$ is dense in $M_0$, so $+\infty$ is a limit of points of
$\Gamma(w)$, which means that $\Gamma(w)$ is unbounded above.

(2) is symmetric to (1).

(3) Let $L$ be the composant of $w$ in $\Cpm$. A subcontinuum of $C$ containing $w$ is a proper
subcontinuum of $\Cpm$ containing $w$, so $\Gamma(w)\subseteq L$. Conversely, a proper subcontinuum
of $\Cpm$ containing $w$ contains neither $+\infty$ nor $-\infty$, since $w$ lies in neither of their
composants; so it lies in $\Gamma(w)$. Hence $\Gamma(w)=L$, which is dense in $\Cpm$; so
$\Gamma(w)$ accumulates at both $+\infty$ and $-\infty$.
\end{proof}

Since $\sigma$ extends to a homeomorphism of $\Cpm$ fixing $\pm\infty$, it maps $K(\pm\infty)$ onto
itself. Hence, for $z\in P$, either all points of $\tau^{-1}(z)$ lie in $K(+\infty)$, or all lie in
$K(-\infty)$, or none lies in $K(+\infty)\cup K(-\infty)$, as already observed in \cite{kuperberg-gammon}.

\begin{definition}\label{def:types}
Let
\[P^+=\tau\bigl(K(+\infty)\setminus\{+\infty\}\bigr),\quad P^-=\tau\bigl(K(-\infty)\setminus\{-\infty\}\bigr),
\quad P^0=P\setminus(P^+\cup P^-).\]
\end{definition}

By the remark above, these three sets partition $P$, and by Lemmas~\ref{lem:D} and~\ref{lem:types}
\begin{equation}\label{eq:types}
\begin{aligned}
z\in P^+&\iff D(z)\text{ is bounded below and unbounded above},\\
z\in P^-&\iff D(z)\text{ is bounded above and unbounded below},\\
z\in P^0&\iff D(z)=\R .
\end{aligned}
\end{equation}
In particular $D(z)$ is unbounded for every $z\in P$. Up to the naming of the two ends, $P^+$ and $P^-$ are the sets
$\tau(K(a)-\{a\})$ and $\tau(K(b)-\{b\})$ of Question~\ref{q:kg}.

\begin{lemma}\label{lem:meager}
Each of $P^+$, $P^-$ and $P^0$ is dense in $P$. The sets $P^+$ and $P^-$ are of the first category
in $P$, so $P^0$ is residual.
\end{lemma}

\begin{proof}
Composants of the pseudo-arc $\Cpm$ are dense in $\Cpm$, and $C$ is open and dense in $\Cpm$ and has no
isolated points. Hence $K(+\infty)\setminus\{+\infty\}$ is dense in $C$, and so is every composant of
$\Cpm$ other than $K(\pm\infty)$; there is such a composant, since $\Cpm$ has $2^{\aleph_0}$ of them.
The continuous surjection $\tau|C\colon C\to P$ maps dense sets onto dense sets, which proves the first
assertion.

For the second, write $K(+\infty)=\bigcup_jL_j$ with each $L_j$ a proper, hence nowhere dense,
subcontinuum of $\Cpm$. For $j\in\mathbb{N}$ and $k\in\Z$ let
$F_{j,k}=L_j\cap\bigl(I\times[\tfrac k3,\tfrac{k+1}3]\bigr)$, a compact subset of $C$ which is nowhere
dense in $C$. Then $P^+=\bigcup_{j,k}\tau(F_{j,k})$, so it suffices to show that each compact set
$\tau(F_{j,k})$ is nowhere dense in $P$. Let $U=C\cap\bigl(I\times(\tfrac k3-\tfrac13,\tfrac{k+1}3+\tfrac13)\bigr)$;
it is open in $C$, contains $F_{j,k}$, and $\tau$ maps it homeomorphically onto an open subset $\tau(U)$
of $P$, because $\tau$ is injective on $I\times J$ for every open interval $J$ of length at most $1$. If
$\tau(F_{j,k})$ contained a nonempty open set $V$ of $P$, then $V\subseteq\tau(U)$, and
$(\tau|U)^{-1}(V)$ would be a nonempty open subset of $C$ contained in $F_{j,k}$, a contradiction. The
same argument applies to $P^-$.
\end{proof}

\section{Continuous surjections preserve the types: Theorem A}\label{sec:A}

\begin{lemma}\label{lem:surj}
Let $f\colon P\to P$ be a continuous surjection, $x\in P$ and $z=f(x)$.
\begin{enumerate}
\item If $N$ is a proper subcontinuum of $P$ containing $z$, and $M$ is the component of $f^{-1}(N)$
containing $x$, then $M$ is a proper subcontinuum of $P$ and $f(M)=N$.
\item If $M$ is a proper subcontinuum of $P$ containing $x$, then $f(M)$ is a proper subcontinuum of
$P$.
\end{enumerate}
\end{lemma}

\begin{proof}
(1) By Cook's theorem $f(M)=N$; and $M\neq P$, since $f(P)=P\neq N$.

(2) This follows from the fact that the pseudo-circle is not a continuous image of the pseudo-arc \cite{Rogers}. 
\end{proof}

For a set $E\subseteq\R$ and $r\geq0$ we write
$N_r(E)=\{s\in\R:\dist(s,E)\le r\}$, and $\dH$ denotes the Hausdorff distance between nonempty
subsets of $\R$, which may be infinite. For an integer $d$ and $E\subseteq\R$, $dE=\{de:e\in E\}$.
Also, $\osc u=\max u-\min u$.

\begin{lemma}\label{lem:key}
Let $f\colon P\to P$ be a continuous surjection of degree $d$, with $\phi\circ f=\phi^de^{2\pi iu}$.
Let $x\in P$, $z=f(x)$, let $N$ be a proper subcontinuum of $P$ containing $z$, and let $M$ be a
proper subcontinuum of $P$ containing $x$ with $f(M)\subseteq N$. Then
\[\phi_{N,z}\circ f|M=d\,\phi_{M,x}+u|M-u(x).\]
If moreover $f(M)=N$, then $\dH\bigl(\phi_{N,z}(N),\,d\,\phi_{M,x}(M)\bigr)\le\osc u$.
\end{lemma}

\begin{proof}
Both sides are maps $M\to\R$ with value $0$ at $x$. Applying $e^{2\pi i(\cdot)}$, the left side gives
$\phi\circ f|M$ and the right side gives $\phi^de^{2\pi iu}e^{-2\pi iu(x)}|M$; these agree up to the
constant factor $e^{-2\pi iu(x)}$, so the two sides differ by a continuous function on the connected
set $M$ with values in $u(x)+\Z$, hence by a constant, which is $0$ at $x$. If $f(M)=N$, then
$\phi_{N,z}(N)=\phi_{N,z}(f(M))$ is the image of the left side, while $d\,\phi_{M,x}(M)$ is the image
of $d\,\phi_{M,x}$, and the two functions differ pointwise by at most $\osc u$.
\end{proof}

\begin{proposition}\label{prop:A}
Let $f\colon P\to P$ be a continuous surjection of degree $d$ with $\phi\circ f=\phi^de^{2\pi iu}$, and
let $x\in P$. Then
\[\dH\bigl(D(f(x)),\,d\,D(x)\bigr)\le\osc u .\]
\end{proposition}

\begin{proof}
Let $z=f(x)$. If $N$ is a proper subcontinuum containing $z$ and $M$ is the component of $f^{-1}(N)$
containing $x$, then $M$ is proper and $f(M)=N$ (Lemma~\ref{lem:surj}(1)), so by Lemma~\ref{lem:key}
the set $\phi_{N,z}(N)$ lies within $\osc u$ of $d\,\phi_{M,x}(M)\subseteq dD(x)$. Hence
$D(z)\subseteq N_{\osc u}(dD(x))$. Conversely, let $M$ be a proper subcontinuum containing $x$. By
Lemma~\ref{lem:surj}(2), $N'=f(M)$ is a proper subcontinuum containing $z$; let $M'$ be the component
of $f^{-1}(N')$ containing $x$. Then $M\subseteq M'$, $f(M')=N'$, and by Lemma~\ref{lem:key},
$d\,\phi_{M,x}(M)\subseteq d\,\phi_{M',x}(M')\subseteq N_{\osc u}(\phi_{N',z}(N'))\subseteq N_{\osc u}(D(z))$.
Hence $dD(x)\subseteq N_{\osc u}(D(z))$.
\end{proof}

\begin{proof}[Proof of Theorem A]
Let $f$ have degree $d$. If $d=0$, then Proposition~\ref{prop:A} says that $D(f(x))$ lies within
$\osc u$ of $\{0\}$, which is impossible since $D(f(x))$ is unbounded\footnote{The fact that $d\neq 0$ also follows from Theorem 5 in \cite{Rogers}}. So $d\neq0$. By
Proposition~\ref{prop:A}, $D(f(x))$ is at finite Hausdorff distance from $dD(x)$. An interval at
finite Hausdorff distance from $\R$ is $\R$, and one at finite distance from a half-line is a
half-line pointing in the same direction; and $dD(x)$ is $\R$, or a half-line pointing in the same
direction as $D(x)$ if $d>0$ and in the opposite one if $d<0$. The assertions now follow from
\eqref{eq:types}. Since $P^0$ and $P^+\cup P^-$ are both nonempty (Lemma~\ref{lem:meager}), $P$ is not
continuously homogeneous.
\end{proof}

\begin{remark}
For a homeomorphism $h$ of $P$ the degree is $\pm1$, and Theorem A says that $h$ preserves $P^0$ and
$P^+\cup P^-$; this is the argument of \cite{kuperberg-gammon}.
\end{remark}

Theorem A can also be proved along the lines of \cite{kuperberg-gammon}, by lifting $f$ to the
pseudo-arc $\Cpm$; Cook's theorem, applied in $\Cpm$, takes the place of the inverse of a
homeomorphism.

\begin{proof}[Alternative proof of Theorem A]
Let $f$ have degree $d$, with $\phi\circ f=\phi^de^{2\pi iu}$; we have seen above that $d\neq0$.
Let $\pi_1\colon A\to I$ be the first projection, and define
\[F\colon C\to\tA,\qquad F(w)=\bigl(\pi_1(f(\tau(w))),\ d\,t(w)+u(\tau(w))\bigr).\]
Since $\pi_2(\tau(w))=e^{2\pi it(w)}=\phi(\tau(w))$, we get
$\pi_2(\tau(F(w)))=\phi(\tau(w))^de^{2\pi iu(\tau(w))}=\phi(f(\tau(w)))$, so $\tau\circ F=f\circ\tau$;
in particular $F(C)\subseteq C$. Moreover $|t(F(w))-d\,t(w)|\le\max|u|$ for $w\in C$. Hence, setting
$F(\pm\infty)=\pm\infty$ if $d>0$ and $F(\pm\infty)=\mp\infty$ if $d<0$, we obtain a continuous map
$F\colon\Cpm\to\Cpm$ that permutes $\{-\infty,+\infty\}$, and $F^{-1}(F(e))=\{e\}$ for
$e\in\{-\infty,+\infty\}$, since $F(C)\subseteq C$. The image $F(\Cpm)$ is a subcontinuum of $\Cpm$
containing $-\infty$ and $+\infty$, so $F(\Cpm)=\Cpm$ by Theorem~\ref{thm:bl}.

Let $e\in\{-\infty,+\infty\}$, let $e'$ be the other point of $\{-\infty,+\infty\}$, and let $w\in C$. We
claim that $w\in K(e)$ if and only if $F(w)\in K(F(e))$. By Theorem~\ref{thm:bl}, no proper
subcontinuum of $\Cpm$ contains both $-\infty$ and $+\infty$. If $M$ is a proper subcontinuum of
$\Cpm$ containing $w$ and $e$, then $e'\notin M$, so $F(M)$ is a subcontinuum containing $F(w)$ and
$F(e)$ but not $F(e')$, since $F^{-1}(F(e'))=\{e'\}$; hence $F(M)$ is proper and $F(w)\in K(F(e))$.
Conversely, let $N$ be a proper subcontinuum of $\Cpm$ containing $F(w)$ and $F(e)$, and let $M$ be the
component of $F^{-1}(N)$ containing $w$. By Cook's theorem $F(M)=N$, so $M$ meets
$F^{-1}(F(e))=\{e\}$; and $e'\notin M$, since $F(e')\notin N$. Thus $M$ is a proper subcontinuum of
$\Cpm$ containing $w$ and $e$, and $w\in K(e)$.

Now let $x\in P$ and $w\in\tau^{-1}(x)$; then $F(w)\in C$ and $\tau(F(w))=f(x)$. By the claim and
Definition~\ref{def:types}, $f(x)\in P^0$ if and only if $x\in P^0$, and for $x\in P^+\cup P^-$ the
point $f(x)$ lies in the class of the same sign as $x$ if $d>0$, and of the opposite sign if $d<0$.
As in the first proof, $P$ is not continuously homogeneous.
\end{proof}

\section{Orbits are of the first category: Theorem B}\label{sec:B}

Theorem A compares only the shapes of the sets $D(z)$. To compare points of the same type we follow how the intervals $\phi_{N,z}(N)$, parametrized by a Whitney map, grow to $D(z)$.

\subsection{Growth of supercomposants}
Let $C(P)$ be the hyperspace of subcontinua of $P$ with the Hausdorff metric, and fix a Whitney map
$\mu\colon C(P)\to[0,1]$ with $\mu(P)=1$: a continuous map with $\mu(\{p\})=0$ for $p\in P$ and
$\mu(B)<\mu(B')$ whenever $B\subsetneq B'$ \cite{illanes-nadler}. Let $z\in P$. Since the subcontinua
of $P$ containing $z$ form a chain, and this chain contains an order arc from $\{z\}$ to $P$
\cite{illanes-nadler}, for every $s\in[0,1]$ there is exactly one subcontinuum $P_s(z)$ of $P$ with
$z\in P_s(z)$ and $\mu(P_s(z))=s$, and the proper subcontinua containing $z$ are exactly the
$P_s(z)$, $s<1$. For fixed $s$ the map $z\mapsto P_s(z)$ is continuous: if $z_i\to z$ and
$P_s(z_i)\to Q$, then $z\in Q$ and $\mu(Q)=s$, so $Q=P_s(z)$. For $s\in[0,1)$ let
\[I_s(z)=\phi_{P_s(z),z}\bigl(P_s(z)\bigr)\subseteq\R .\]
This is a compact interval containing $0$; $I_0(z)=\{0\}$, $I_s(z)\subseteq I_{s'}(z)$ for $s\le s'$,
and $D(z)=\bigcup_{s<1}I_s(z)$. By Lemma~\ref{lem:lift}, $I_s(z)=t(\tilde N_w)-t(w)$ for any
$w\in\tau^{-1}(z)$, where $N=P_s(z)$: the interval of heights reached by the piece of the supercomposant
of $w$ lying over $P_s(z)$, measured from $w$.

\begin{lemma}\label{lem:cont}
For every $s\in[0,1)$ the map $z\mapsto I_s(z)$ is continuous, with respect to the Hausdorff metric on
compact subsets of $\R$.
\end{lemma}

\begin{proof}
Fix $z_0\in P$, let $N_0=P_s(z_0)$ and $h=\phi_{N_0,z_0}$. By the Tietze theorem $h$ extends to a map
$H\colon P\to\R$. The map $g=\phi\cdot e^{-2\pi iH}$ equals $1$ on $N_0$, so the set
$U=g^{-1}(\Si\setminus\{-1\})$ is an open neighbourhood of $N_0$, and on $U$ we can write
$g=e^{2\pi i\ell}$ with $\ell\colon U\to(-\tfrac12,\tfrac12)$ continuous and $\ell=0$ on $N_0$. Then
$\hat h=H+\ell$ is a lift of $\phi|U$ extending $h$. Let $V$ be a compact neighbourhood of $N_0$ in $U$.
If $z$ is close enough to $z_0$, then $P_s(z)\subseteq V$, and $\hat h|P_s(z)-\hat h(z)$ is the lift
of $\phi|P_s(z)$ vanishing at $z$, so $I_s(z)=\hat h(P_s(z))-\hat h(z)$. As $z\to z_0$, $P_s(z)\to N_0$
and $\hat h$ is uniformly continuous on $V$, so $I_s(z)\to\hat h(N_0)-\hat h(z_0)=I_s(z_0)$.
\end{proof}

\subsection{The sets $E^x_{d,R}$}
\begin{figure}
    \centering
    \includegraphics[width=0.5\linewidth]{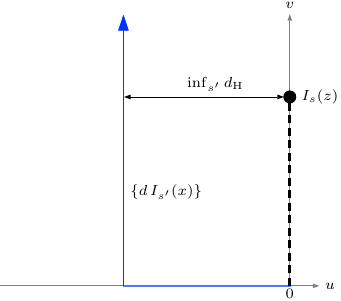}
    \caption{Representing an interval $[u,v]$ by the point $(u,v)$, a chain of intervals growing from
$\{0\}$ becomes a curve starting at the origin and moving left and up. The blue curve represents the
intervals $d\,I_{s'}(x)$, which first grow downwards and then upwards; the dashed segment represents
the intervals $I_s(z)$, which first grow upwards, and the dot is one of them. The infimum in the
definition of $E^x_{d,R}$ is the distance from the dot to the blue curve, indicated by the double
arrow.}\label{fig:curves}
\end{figure}

Fix a point $x\in P$. For $d\in\Z$ and $R\in\mathbb{N}$ let
\[E^x_{d,R}=\Bigl\{z\in P:\ \inf_{s'<1}\dH\bigl(I_s(z),\,d\,I_{s'}(x)\bigr)\le R\ \text{ for every }s<1\Bigr\}.\]
Namely, $z\in E^x_{d,R}$ if the growth of the supercomposants over $z$ follows, within $R$ at every
stage, the growth of those over $x$ stretched by the factor $d$. One can represent an interval $[u,v]$
by the point $(u,v)$ in $\mathbb{R}^2$, and then see $\dH$ as the supremum metric. This way the intervals
$d\,I_{s'}(x)$ form a curve, and the infimum is the distance from the point representing $I_s(z)$ to
that curve (see Figure~\ref{fig:curves}). The infimum, rather than the existence of a suitable $s'$, is used to make the following lemma true.

\begin{lemma}\label{lem:closed}
Each set $E^x_{d,R}$ is closed in $P$.
\end{lemma}

\begin{proof}
For a compact set $K\subseteq\R$, the function $K\mapsto\inf_{s'<1}\dH(K,d\,I_{s'}(x))$ is
$1$-Lipschitz with respect to $\dH$, by the triangle inequality. By Lemma~\ref{lem:cont}, for each
$s<1$ the function $F_s(z)=\inf_{s'<1}\dH(I_s(z),d\,I_{s'}(x))$ is therefore continuous on $P$, and
$E^x_{d,R}=\bigcap_{s<1}F_s^{-1}([0,R])$ is closed.
\end{proof}

\begin{lemma}\label{lem:coarse}
If $z\in E^x_{d,R}$, then $\dH(D(z),dD(x))\le R$. In particular $E^x_{0,R}=\emptyset$, and for
$d\neq0$ the set $E^x_{d,R}$ is contained in $P^0$ if $x\in P^0$, in $P^{\pm}$ if $x\in P^\pm$ and
$d>0$, and in $P^{\mp}$ if $x\in P^\pm$ and $d<0$.
\end{lemma}

\begin{proof}
Let $\varepsilon>0$. For each $s<1$ choose $s'$ with $\dH(I_s(z),d\,I_{s'}(x))\le R+\varepsilon$; then
$I_s(z)\subseteq N_{R+\varepsilon}(dD(x))$, so $D(z)\subseteq N_{R+\varepsilon}(dD(x))$. Conversely, fix
$s'<1$. Since $D(z)$ is unbounded and is the union of the increasing family $I_s(z)$, there is $s$ with
$\diam I_s(z)>\diam\bigl(d\,I_{s'}(x)\bigr)+2(R+\varepsilon)$. Choose $s''$ with
$\dH(I_s(z),d\,I_{s''}(x))\le R+\varepsilon$; then $\diam(d\,I_{s''}(x))>\diam(d\,I_{s'}(x))$, so
$s''>s'$ and $d\,I_{s'}(x)\subseteq d\,I_{s''}(x)\subseteq N_{R+\varepsilon}(I_s(z))\subseteq
N_{R+\varepsilon}(D(z))$. Thus $dD(x)\subseteq N_{R+\varepsilon}(D(z))$. Letting $\varepsilon\to0$
gives the inequality. The rest follows as in the proof of Theorem A: $D(z)$ is unbounded, so it cannot
be within finite distance of $0D(x)=\{0\}$, and for $d\ne0$ the shape of $D(z)$ is determined by that
of $dD(x)$.
\end{proof}

\subsection{Proof of Theorem B}

\begin{lemma}\label{lem:reach}
If $f\colon P\to P$ is a continuous surjection of degree $d$ with $\phi\circ f=\phi^de^{2\pi iu}$, then
$f(x)\in E^x_{d,R}$ for every integer $R\ge\osc u$.
\end{lemma}

\begin{proof}
Let $z=f(x)$ and $s<1$. Let $N=P_s(z)$ and let $M$ be the component of $f^{-1}(N)$ containing $x$.
By Lemma~\ref{lem:surj}(1), $M$ is a proper subcontinuum of $P$ containing $x$ with $f(M)=N$, so
$M=P_{s'}(x)$ for $s'=\mu(M)<1$, and by Lemma~\ref{lem:key},
$\dH(I_s(z),d\,I_{s'}(x))\le\osc u$.
\end{proof}

\begin{proof}[Proof of Theorem B]
Let $x\in P$. By Lemma~\ref{lem:reach} and Theorem A,
\[\cO(x)\subseteq\bigcup_{d\in\Z\setminus\{0\}}\ \bigcup_{R\in\mathbb{N}}E^x_{d,R}.\]
Each $E^x_{d,R}$ is closed (Lemma~\ref{lem:closed}) and, by Lemma~\ref{lem:coarse}, contained in one of
the sets $P^0$, $P^+$, $P^-$. Its complement therefore contains one of the other two, which is dense
by Lemma~\ref{lem:meager}. A closed set whose complement is dense has empty interior. So $\cO(x)$ is
contained in a countable union of closed nowhere dense sets.
\end{proof}

\section{Continuum many orbits: Theorem C}\label{sec:C}

Let $\mathcal{S}$ be the set of continuous self-surjections of $P$, with the uniform metric. It is a
closed subset of the Polish space $C(P,P)$, since a uniform limit of surjections of a compact space is
a surjection; so $\mathcal{S}$ is Polish. Let
\[\mathcal{R}=\{(x,y)\in P\times P:\ y=f(x)\text{ for some }f\in\mathcal{S}\}.\]

\begin{lemma}\label{lem:analytic}
$\mathcal{R}$ is an analytic subset of $P\times P$, and it is of the first category in $P\times P$.
\end{lemma}

\begin{proof}
$\mathcal{R}$ is the projection to $P\times P$ of the closed set
$\{(f,x,y)\in\mathcal{S}\times P\times P: f(x)=y\}$, hence analytic. Analytic sets have the Baire
property (Lusin--Sierpi\'nski, see \cite[Ch.~21]{kechris}). For every $x\in P$ the vertical section $\mathcal{R}_x=\cO(x)$ is of the
first category, by Theorem B. By the Kuratowski--Ulam theorem \cite[8.41]{kechris}, a set with the
Baire property all of whose vertical sections are of the first category is of the first category.
\end{proof}

\begin{proof}[Proof of Theorem C]
Let $G=P^0$, a residual set (Lemma~\ref{lem:meager}). The set
\[\mathcal{M}=\mathcal{R}\cup\bigl((P\setminus G)\times P\bigr)\]
is of the first category in $P\times P$. Since $P$ is a perfect Polish space, Mycielski's theorem
\cite{mycielski}, \cite[19.1]{kechris} gives a Cantor set $K\subseteq P$ with $(x,y)\notin\mathcal{M}$
for all distinct $x,y\in K$. Then $K\subseteq G$: a point $x\in K\setminus G$ would give
$(x,y)\in\mathcal{M}$ for every $y\in K\setminus\{x\}$. And no $f\in\mathcal{S}$ maps a point of $K$ to
another point of $K$. Homeomorphisms belong to $\mathcal{S}$, so distinct points of $K$ lie in distinct
orbits of the homeomorphism group $\mathcal{H}(P)$; hence there are at least, and therefore exactly,
$2^{\aleph_0}$ orbits, and $2^{\aleph_0}$ of them meet $P^0$. Each orbit $\mathcal{H}(P)x$ is contained in
$\cO(x)$, hence is of the first category by Theorem B.
\end{proof}

\begin{corollary}\label{cor:composants}
The composants of $P$ fall into $2^{\aleph_0}$ classes under homeomorphisms of $P$, and the composants
contained in $P^0$ fall into $2^{\aleph_0}$ of these classes. In particular, the sets $P^+$ and $P^-$ of
Question~\ref{q:kg} do not classify the composants of $P$ up to homeomorphisms.
\end{corollary}

\begin{proof}
By \cite{kennedy-rogers} every orbit of $\mathcal{H}(P)$ is a union of composants. Composants of points
in distinct orbits are therefore not equivalent under homeomorphisms, and Theorem C provides
$2^{\aleph_0}$ points of $P^0$ in pairwise distinct orbits. Since $P^0$ is a union of composants (by Lemmas~\ref{lem:D} and~\ref{lem:types},
$\tau(\Gamma(w))$ is the composant of $\tau(w)$ and $\Gamma(w)$ lies in the composant of $w$ in
$\Cpm$), and is invariant under homeomorphisms (Theorem A), the classification of its
composants is not determined by $P^+$ and $P^-$.
\end{proof}

\section{Pseudo-solenoids}\label{sec:sol}

Every pseudo-solenoid is the inverse limit $S=\varprojlim(P_k,p_k)$ of pseudo-circles with covering
maps $p_k\colon P_k\to P_{k-1}$ of degrees $n_k$, where $P_0=P$; let $\pi_0\colon S\to P$ be the
projection. Locally $\pi_0$ is the projection of a product with a Cantor set, so it is open, and
preimages of dense, respectively nowhere dense, subsets of $P$ are dense, respectively nowhere dense,
in $S$.

\begin{theorem}\label{thm:sol}
Theorems A, B and C hold for every pseudo-solenoid $S$ in place of $P$, with the degree $d$ replaced by
a nonzero rational number, and $P^0$, $P^\pm$ replaced by $\pi_0^{-1}(P^0)$, $\pi_0^{-1}(P^\pm)$.
\end{theorem}

\begin{proof}
If $g\colon M\to P$ is a map of a continuum $M$ all of whose maps into $\Si$ are inessential, then
$g(M)\neq P$: if $h$ is a lift of $\phi\circ g$, then $(\pi_1\circ g,h)$ maps $M$ onto a continuum in
$C$ which $\tau$ maps onto $g(M)$, so this follows from Lemma~\ref{lem:inj}.

Let $N$ be a proper subcontinuum of $P$. As $N$ is arc-like, the coverings $p_k$ are trivial over the
corresponding subcontinua, so the components of $\pi_0^{-1}(N)$ are mapped homeomorphically onto $N$ by
$\pi_0$. If $B$ is a proper subcontinuum of $S$, then $B$ is arc-like, so $\pi_0(B)\neq P$ by the
previous paragraph, and $B$ is contained in, hence equal to, a component of $\pi_0^{-1}(\pi_0(B))$.
Thus, for $s\in S$, $B\mapsto\pi_0(B)$ is an inclusion-preserving bijection from the proper
subcontinua of $S$ containing $s$ onto those of $P$ containing $\pi_0(s)$; we move $D$ and $I_s$ to
$S$ by $D(s)=D(\pi_0(s))$ and $I_s(s')=I_s(\pi_0(s'))$.

Let $F\colon S\to S$ be a continuous surjection. Since $\check H^1(S;\Z)=\varinjlim(\Z\xrightarrow{n_1}\Z\xrightarrow{n_2}\cdots)$,
there are $k$ and $a\in\Z$ with $\phi\circ\pi_0\circ F=(\phi_k\circ\pi_k)^ae^{2\pi iu}$, where
$\pi_k\colon S\to P_k$ is the projection and $\phi_k\colon P_k\to\Si$ satisfies
$\phi\circ p_1\circ\dots\circ p_k=\phi_k^{n_1\cdots n_k}$. On a proper subcontinuum of $S$, lifts of
$\phi_k\circ\pi_k$ are lifts of $\phi\circ\pi_0$ divided by $n_1\cdots n_k$, so Lemma~\ref{lem:key}
holds with $d$ replaced by $q=a/(n_1\cdots n_k)\in\mathbb{Q}$. Lemma~\ref{lem:surj} holds for $S$: (1)
by Cook's theorem, and (2) by the first paragraph applied to $\pi_0\circ F|M$. The proofs of
Proposition~\ref{prop:A}, Theorem A and Lemma~\ref{lem:reach} now apply, and give
$F(x)\in\pi_0^{-1}\bigl(E^{\pi_0(x)}_{q,R}\bigr)$ for $R\ge\osc u$. As $q$ ranges over a countable set,
and $\pi_0^{-1}$ preserves closed and nowhere dense sets, the proof of Theorem B applies, and the proof
of Theorem C is unchanged.
\end{proof}

\section*{Acknowledgements}
This article has been supported by EU funds under the project "Increasing the resilience of power grids in the context of decarbonisation, decentralisation and sustainable socioeconomic development", CZ.02.01.01/\allowbreak 00/\allowbreak 23\_021/\allowbreak 0008759, through the Operational Programme Johannes Amos Comenius.

\end{document}